\documentclass[11pt,leqno]{amsart}
\usepackage[T1]{fontenc}
\usepackage[utf8]{inputenc}
\usepackage[english]{babel}

\usepackage{amsmath, amsthm, amssymb}
\usepackage{esint} %use \fint for average integral

\usepackage{hyperref}
\usepackage{theoremref}
\usepackage{graphicx}
\usepackage{enumerate}

\usepackage{csquotes} %When loading babel, need this to remove warning when using biblatex
\usepackage[
backend=biber,
style=alphabetic,
maxbibnames=99, 
]{biblatex}
\usepackage{thmtools}
\theoremstyle{plain}
\declaretheorem[title=Theorem, parent=section]{thm}
\declaretheorem[title=Lemma,sibling=thm]{lem}
\declaretheorem[title=Proposition,sibling=thm]{prop}

\theoremstyle{definition}

\declaretheorem[title=Remark,sibling=thm]{remark}
\declaretheorem[title=Remark, numbered=no]{remark*}

\numberwithin{equation}{section}

\usepackage[backgroundcolor=white, bordercolor=blue,linecolor=blue]{todonotes}
\newcommand{\R}{\mathbb{R}}

\renewcommand{\S}{\mathbb{S}}

\newcommand{\cH}{\mathcal{H}}

\newcommand{\cC}{\mathcal{C}}

\newcommand{\cM}{\mathcal{M}}

\newcommand{\cL}{\mathcal{L}}

\newcommand{\cJ}{\mathcal{J}}

\newcommand{\rH}{\mathrm{H}}
\newcommand{\eps}{\varepsilon}

\DeclareMathOperator{\id}{id}
\DeclareMathOperator{\supp}{supp}

\renewcommand{\div}{\operatorname{div}}

\DeclareMathOperator{\Per}{Per}

\DeclareMathOperator{\PV}{PV}
\newcommand{\dd}{\mathop{}\!\mathrm d} % differential 

\newenvironment{PDE}
	{ \left \{
	\begin{array}{r@{ \ }l @{\quad \: \;} l}
	}
	{
	\end{array} \right . 
	}

\begin{document}

\allowdisplaybreaks
\title[Stable, \(s\)-minimal cones in \(\R^3\) are flat]{Stable, \(s\)-minimal cones in \(\R^3\) are flat}

\author{Jack Thompson}

\address{Department of Mathematics, KTH, Lindstedsv\"agen 25, 100 44 Stockholm, Sweden}
\email{jackth@kth.se}



\allowdisplaybreaks

\begin{abstract}
We prove that, for every \(s\in(0,1)\), the only stable \(s\)-minimal cones in \(\R^3\) with smooth boundary away from the origin are halfspaces. 
\end{abstract}

\allowdisplaybreaks 
\maketitle

\section{Introduction and main results}

Nonlocal minimal surfaces are a generalisation of classical minimal surfaces that arise naturally in a variety of geometric variational problems involving long-range interactions. From a purely mathematical perspective, one of the central problems is to understand the regularity of nonlocal minimal surfaces. The foundations of the regularity theory were laid by Caffarelli, Roquejoffre and Savin in their seminal work \cite{caffarelli_nonlocal_2010}. Although the development of this theory has closely paralleled that of classical minimal surfaces, significantly less is known in the nonlocal setting. For a general overview, see \cite{dipierro_nonlocal_2018}.

As in the classical case, the regularity theory of nonlocal minimal surfaces leads naturally to the study of cones, that is, sets that are invariant under dilations about the origin. Indeed, cones arise as blow-up limits of nonlocal minimal surfaces and, in particular, describe the geometry of singularities at infinitesimal scales. Consequently, the regularity of minimisers hinges on determining the dimensions in which all nontrivial minimising cones are flat, that is, halfspaces.

Recall that, for \(s\in(0,1)\), a set is said to be \(s\)-minimal if it is a stationary point of the \(s\)-perimeter, in which case its boundary is referred to as a nonlocal minimal surface, or \(s\)-minimal surface. An \(s\)-minimal set is said to be stable if the second variation of its \(s\)-perimeter is non-negative under all smooth, compactly supported deformations. In this paper, we consider the more general problem of classifying stable \(s\)-minimal cones. Since every minimising cone is stable, a classification of stable cones yields, in particular, a classification of minimising cones.

To put this problem into perspective, let us first recall what is known in the classical setting. The optimal dimension ranges for the flatness of minimising cones and stable minimal cones were established in the 1960s through the contributions of several mathematicians. In the plane, a comparison with chords shows that minimising cones are halfplanes, and the cross \(\{x_1x_2>0\}\) is a non-flat example of a stable, minimal cone. Fleming \cite{fleming_oriented_1962} proved flatness of minimising cones in \(\R^3\) in 1962, and Almgren \cite{almgren_interior_1966} extended the result to \(\R^4\) in 1966. In 1968, Simons \cite{simons_minimal_1968} proved that every stable minimal cone in \(\R^n\) with smooth boundary away from the origin is flat for \(3\leq n\leq 7\). He also established the stability of the cone \(\{(x,y)\in \R^4 \times \R^4 \text{ s.t} \vert x\vert <\vert y \vert\}\), now referred to as the Simons cone. In 1969, Bombieri, De Giorgi and Giusti \cite{bombieri_minimal_1969} proved that the Simons cone minimises the perimeter, thereby establishing the sharpness of the dimension bound even among minimising cones

In the nonlocal setting, the corresponding dimension ranges remain largely unknown, and even their dependence on the fractional parameter \(s\) is poorly understood. For \(s\) sufficiently close to one, the classical dimension bounds remain sharp in the nonlocal setting. Caffarelli and Valdinoci~\cite{caffarelli_regularity_2013} proved that minimising cones in \(\R^n\) are flat for \(2\leq n\leq 7\). In the same regime, Cabr\'e, Cinti and Serra~\cite{cabre_stable_2020} proved that every stable \(s\)-minimal cone in \(\R^3\) with smooth boundary away from the origin is flat. Chan, Dipierro, Serra and Valdinoci~\cite{chan_nonlocal_2026} extended this result to \(\R^4\), and more recently Dipierro, Serra, Tsiamis and Valdinoci~\cite{dipierro_stable_2026} established it for all \(3\leq n\leq 7\). In \(\R^8\), Novaga and Paolini~\cite{novaga_fractional_2026} proved that the Simons cone minimises the \(s\)-perimeter for \(s\) sufficiently close to one, a result subsequently extended to every \(s\in(0,1)\) by del Pino and Wei~\cite{delpino_minimality_2026}.

In dimension seven, however, the restriction on \(s\) in the flatness results is essential even for minimising cones. D\'avila, del Pino and Weii~\cite{davila_nonlocal_2018} proved that, for every \(s\in(0,1)\) and \(m,n\geq1\), there exists a unique \(\alpha=\alpha_{m,n}(s)>0\) such that the cone \begin{align*}
\big \{(x,y)\in\mathbb R^m\times\mathbb R^n:
\vert y\vert>\alpha\vert x\vert\big \}
\end{align*} is \(s\)-minimal. Such cones are referred to as nonlocal Lawson cones of type \((m,n)\). They also showed that these cones are stable whenever \(m+n=7\) and \(s\) is sufficiently close to zero. %
%D\'avila, del Pino and Wei~\cite{davila_nonlocal_2018} constructed non-flat \(s\)-minimal Lawson cones in  \(\R^7\) that are stable for \(s\) sufficiently close to zero. 
Recently, Palatucci~\cite{palatucci_singular_2026} proved that the cone of type \((4,3)\) is in fact minimising in this regime. Gui, Qian, Wei and Zhao determined the stability threshold for each of these cones~\cite{gui_stability_2026} and showed that the cone of type \((4,3)\) is minimising throughout its range of stability~\cite{gui_nonlocal_2026}.

It is therefore natural to ask in which dimensions flatness holds for every \(s\in(0,1)\). Savin and Valdinoci~\cite{savin_regularity_2013} proved that this is the case for minimising cones in the plane. For \(s\) sufficiently close to zero, Caselli~\cite{caselli_stable_2025} proved flatness of stable \(s\)-minimal cones in the plane, and Tsiamis~\cite{tsiamis2026stablesminimalconesmathbbr3} established the corresponding result in \(\R^3\). Thus, in dimension three, flatness of stable \(s\)-minimal cones was known for \(s\) close to either endpoint of \((0,1)\). Our main result establishes flatness throughout this interval.

\begin{thm}\thlabel{thm:classification-R3}
Let \(0<s<1\) and let \(E\subset\R^3\) be a stable \(s\)-minimal cone such that \(\partial E\setminus\{0\}\) is smooth. Then \(E\) is a halfspace.
\end{thm} 

We describe the strategy of the proof in detail below. However, a key ingredient in the proof of \thref{thm:classification-R3} is the following geometric inequality, which holds in every dimension and does not require stability. For classical minimal cones, the monotonicity formula for area implies that the link has measure at least that of an equator. We recover the same sharp bound for \(s\)-minimal cones by estimating the extension energy from below using monotonicity and from above using a spherical Crofton formula. 

\begin{thm} \thlabel{thm:measure-link-est}
 Suppose that \(E\subset\mathbb R^n\) is an \(s\)-minimal cone such that \(\partial E\setminus\{0\}\) is smooth. If \(\Sigma=\partial E\cap\mathbb S^{n-1}\) then \begin{align*}
 \cH^{n-2}(\Sigma) \geq \cH^{n-2}(\S^{n-2})
 \end{align*} with equality if and only \(E\) is a halfspace.
\end{thm}

\subsection{Strategy of proof} 
\subsubsection*{The classical case} To motivate the strategy of our proof, we summarise a classification result for stable minimal cones. It is different to the `standard proof' given by Simons and only works for the dimension range \(3\leq n\leq 5\), although it can be adapted to obtain the obtain dimension range \(3\leq n\leq 7\), see Footnote~\ref{fnote:optimal-dim}. Indeed, consider a stable minimal cone for the classical perimeter in \(\R^n\), with \(n\geq3\). Write \begin{align*}
\cM=\partial E\setminus\{0\},\qquad
 \Sigma=\partial E\cap\S^{n-1},
\end{align*} and suppose \(\cM\) is smooth. Its unit normal \(\nu\) has degree zero and the norm of its second fundamental form, denoted by \(c\), has degree \(-1\). In particular \(c^2=\vert \nabla_\Sigma\nu\vert ^2\). Classical stability gives \begin{align*}
\int_{\cM}\vert \nabla_{\cM}\xi\vert ^2 \dd \cH^{n-1}
 \geq \int_{\cM}c^2\xi^2\dd \cH^{n-1}
 \qquad\text{for every }\xi\in C_c^\infty(\cM).
\end{align*} Set \(\xi(r\omega)=\eta(r)\varphi(\omega)\), with \(\eta\in C_c^\infty(0,\infty)\) and \(\varphi\in C^\infty(\Sigma)\). Polar coordinates yield
\begin{equation}\label{eq:classical-stability-aux}
  \frac{\int_0^{+\infty} r^{n-2}\vert\eta'\vert^2\dd r}{\int_0^{+\infty} r^{n-4}\eta^2\dd r} \int_\Sigma\varphi^2\dd \cH^{n-2} \geq \int_\Sigma\big(c^2\varphi^2-\vert \nabla_\Sigma\varphi\vert ^2\big)\dd \cH^{n-2}
\end{equation}
whenever \(\eta\neq 0\). To optimise the radial factor, we choose \(\eta(r)=\eta_\eps (r)=r^{-\frac{n-3}2 }\chi_\eps(r) \) where \(\chi_\eps\in C^\infty_c(0,+\infty)\) is a bump function equal to \(1\) on the interval \((\eps,1)\).
Then the Hardy quotient becomes \begin{align}
 \frac{\int_0^{+\infty} r^{n-2}\vert\eta'_\eps\vert^2\dd r}{\int_0^{+\infty} r^{n-4}\eta^2_\eps\dd r} &= \frac{(n-3)^2}4 +   \frac{\int_0^{+\infty} r^{n-2}\vert \chi_\eps'\vert^2\dd r}{\int_0^{+\infty} r^{n-4}\chi_\eps^2\dd r}.\label{eq:Hardy-quotient}
\end{align} As \(\eps\to 0\), the remainder term is \(O(\vert \log \eps \vert^{-1})\), so taking the limit we obtain the angular stability inequality
\begin{align}\label{eq:classical-angular-stability}
 \int_\Sigma\big(c^2\varphi^2-\vert \nabla_\Sigma\varphi\vert ^2\big)\dd \cH^{n-2}
 \leq \frac{(n-3)^2}{4}\int_\Sigma\varphi^2\dd \cH^{n-2}  \qquad \text{for all }\varphi \in C^\infty(\Sigma).
\end{align} 

Next, test with \begin{align}\label{eq:test-intro}
 \varphi=1-\bar\nu\cdot\nu,\qquad \bar\nu=\fint_\Sigma\nu \dd \cH^{n-2} .
 \end{align}
This is the same test function we will use in the proof of \thref{thm:classification-R3} and is a particular choice from the family of test functions \(1-a\cdot\nu\), \(a\in\mathbb R^n\), employed by Tsiamis in the proof of \cite[Corollary 3.6]{tsiamis2026stablesminimalconesmathbbr3}. Translations give the Jacobi equation \(\Delta_\Sigma\nu+c^2\nu=0\), component by component. Hence \(\Delta_\Sigma\varphi+c^2\varphi=c^2\). Integrating this identity, then testing it with \(\varphi\), gives \begin{align*}
\int_\Sigma c^2 \dd \cH^{n-2} =\int_\Sigma c^2\varphi \dd \cH^{n-2}
 =\int_\Sigma\big(c^2\varphi^2-\vert \nabla_\Sigma\varphi\vert ^2\big) \dd \cH^{n-2}.
\end{align*} Since \(\varphi^2=(\nu\cdot(\nu-\bar\nu))^2\leq\vert \nu-\bar\nu\vert ^2\), \eqref{eq:classical-angular-stability} implies \begin{align*}
 \int_\Sigma c^2 \dd \cH^{n-2} \leq \frac{(n-3)^2}{4}\int_\Sigma\vert \nu-\bar\nu\vert^2  \dd \cH^{n-2} .
\end{align*} Since \(\Sigma\) is a closed embedded minimal hypersurface of \(\S^{n-1}\), it is necessarily connected by Frankel's theorem, so we may apply the eigenvalue estimate of Choi and Wang \cite[Corollary 3]{choi_first_1983} to obtain \begin{align*}
\frac{n-2}2\int_\Sigma\vert \nu-\bar\nu\vert  \dd \cH^{n-2}  \leq \int_\Sigma c^2 \dd \cH^{n-2} \leq \frac{(n-3)^2}{4}\int_\Sigma\vert \nu-\bar\nu\vert  \dd \cH^{n-2} .
\end{align*} For\footnote{\label{fnote:optimal-dim}Although this argument only proves that stable minimal cones in \(\R^n\) are flat for \(3\leq n \leq 5\), one may still use the test function in~\eqref{eq:test-intro} to obtain the classification in the optimal range \(3\leq n \leq 7\). Indeed, in a recent result of Nifa \cite[Theorem 1.1]{Nifa2026SharpSchrodinger}, it is proven that \begin{align*}
\int_\Sigma c^2 \dd \cH^{n-2} \geq (n-2) \cH^{n-2}(\Sigma). 
\end{align*} This yields \begin{align*}
(n-2) \cH^{n-2}(\Sigma) \leq \frac{(n-3)^2}{4}\int_\Sigma\vert \nu-\bar\nu\vert ^2 \dd \cH^{n-2} \leq  \frac{(n-3)^2}{4} \cH^{n-2}(\Sigma).
\end{align*} For  \(3\leq n \leq 7\), this yields a contradiction unless \(\nu\) is a constant.} \(3\leq n \leq 5\), this forces \(\nu\) to be a constant.

\subsubsection*{The nonlocal case} Now we summarise the strategy of \thref{thm:classification-R3}. In what follows, \(c^2_s\) and \(\cJ_s\) denote nonlocal analogues of the normed squared of the second fundamental form and the Jacobi operator respectively, see Section~\ref{sec:prelim} for definitions. We emphasise that the techniques of our proof are valid in all dimension \(n\geq 3\), but we only obtain the classification when \(n=3\) because our estimates are not sufficiently sharp in higher dimensions. For this reason, we choose to always treat the case with general \(n\) and specialise to \(n=3\) only at the very end of the proof.

We begin, as in the classical case, with the stability inequality for \(s\)-minimal surfaces: \begin{align}\label{eq:stability}
 \iint_{\cM\times\cM }\frac{(\xi(x)-\xi(y))^2}{\vert x-y\vert ^{n+s}}
 \dd \cH^{n-1}_y\dd \cH^{n-1}_x \geq \int_{\cM} c_s^2\xi^2\dd \cH^{n-1}
 \qquad\text{for }\xi\in C_c^\infty(\cM).
\end{align} Separating variables then optimising in the radial variable leads to a nonlocal angular stability inequality analogous to~\eqref{eq:classical-angular-stability}: \begin{align*}
\int_\Sigma \int_\Sigma  \varphi(\omega ) \varphi(\theta) K(\omega\cdot \theta) \dd \cH^{n-2}_\theta \dd \cH^{n-2}_\omega  \geq \int_\Sigma \varphi \mathcal J_s \varphi \dd \cH^{n-2}, \qquad\text{for all }\varphi \in C^\infty(\Sigma).
\end{align*} This inequality was originally proven in \cite[Proposition~2.10]{tsiamis2026stablesminimalconesmathbbr3}, but, for completeness, we re-state it here in the notation of this article in \thref{thm:angular-stability-ineq}. We also provide an alternative proof inspired by the proof described above in between~\eqref{eq:classical-stability-aux} and~\eqref{eq:Hardy-quotient}. Importantly, in contrast with the classical case, points on different rays interact, so the radial cut-off produces a nonlocal kernel \((\omega,\theta ) \mapsto K(\omega\cdot \theta)\) on the link in place of the scalar Hardy constant \((n-3)^2/4\). For the proof of \thref{thm:classification-R3}, this necessitates a purely nonlocal step where we prove \begin{align*}
\int_\Sigma K(\omega\cdot \theta) \dd \cH^{n-2}_\theta \leq M +\lambda c_s^2(\omega) \qquad \text{for all }\omega \in \Sigma
\end{align*} for explicit constants \(M\) and \(\lambda\), see \thref{thm:technical-cone-est}. The constant \(M\) is sharp (it is precisely the value of the left-hand side with \(\Sigma\) replaced with an equator containing \(\omega\)), but we have an additional error term involving \(c_s^2\) that we later absorb. This estimate leads to the inequality \begin{align*}
\int_\Sigma \varphi \mathcal J_s \varphi \dd \cH^{n-2} \leq M \int_{\Sigma } \varphi^2 \dd \cH^{n-2} +\lambda \int_{\Sigma } c_s^2 \varphi^2 \dd \cH^{n-2}
\end{align*} for all \(\varphi \in C^\infty(\Sigma)\).

Next, we choose the test function \(\varphi\) as in~\eqref{eq:test-intro}. The useful feature of \eqref{eq:test-intro} is that it requires only the Jacobi fields generated by translations as in the classical case. The same test gives the exact identity \begin{align*}
\int_\Sigma\varphi\cJ_s\varphi\dd \cH^{n-2}=\int_\Sigma c_s^2\dd \cH^{n-2} .
\end{align*} Since \(\varphi\leq 2\), the properties of \(\cJ_s\varphi\) and the earlier estimates imply \begin{align*}
B_{n,s} \int_\Sigma c_s^2\dd \cH^{n-2} \leq  M \int_{\Sigma } \varphi^2 \dd \cH^{n-2}
\end{align*} where \(B_{n,s} =1-2\lambda\). Finally, in \thref{thm:Poincare-ineq}, to replace the estimate of Choi and Wang in the classical case, we prove a Poincar\'e inequality \begin{align*}
\int_\Sigma\vert \nu - \bar \nu\vert ^2 \dd \cH^{n-2}
\leq
\frac C {\cH^{n-2}(\Sigma )}
\int_\Sigma c_s^2 \dd \cH^{n-2}
\end{align*} valid for all cones (not necessarily \(s\)-minimal) and use \thref{thm:measure-link-est} to conclude \begin{align*}
B_{n,s} \int_\Sigma c_s^2\dd \cH^{n-2} \leq  A_{n,s} \int_{\Sigma } c_s^2 \dd \cH^{n-2}
\end{align*} for another explicit constant \(A_{n,s}\). In Appendix~\ref{sec:constants}, we prove that \(A_{3,s}<B_{3,s}\) from which we conclude \(E\) is flat when \(n=3\). Moreover, in Appendix~\ref{sec:constants} we also show \(B_{n,s}<A_{n,s}\) whenever \(n\geq 4\), so no conclusion may be drawn in higher dimensions.

\subsection*{Organisation of paper} In Section 2, we give basic definitions and notation, and prove the nonlocal angular stability inequality. In Section 3, we prove \thref{thm:measure-link-est}. In Section 4, we estimate the nonlocal kernel appearing in the angular stability inequality and prove a Poincar\'e-type inequality. In Section 5, we give the proof of \thref{thm:classification-R3}. In Appendix~\ref{sec:constants},  we evaluate and estimate the explicit constants appearing throughout the article. 

\subsection*{AI declaration} The main ideas of this paper emerged from discussions with Chat GPT-6.3 Astra. The arguments were subsequently checked thoroughly, simplified, and refined. The exposition of the proofs and the interpretation of the results are entirely the authors.

\section{Preliminaries} \label{sec:prelim}

\subsection{Definitions and notation}

Throughout the paper \(0<s<1\) and \(n\geq2\). We identify measurable sets that agree up to null sets and take the representative consisting of the points of density one. We also define a cone to be a measurable set \(E\subset \R^n\) such that \(\lambda E=E\) for every \(\lambda >0\) and \(0\in \partial E\). The assumption \(0\in \partial E\) is simply to prevent \(E\) being trivial, that is, \(E\) is empty or the full space \(\R^n\). Smoothness of \(\partial E\setminus \{0\}\) means that for all \(x\in \partial E\setminus \{0\}\) there exists a ball \(B\) centred at \(x\) such that \(E\cap B\) is the epigraph of a smooth function over the tangent space of \(\partial E\) at \(x\). The link of a cone \(E\) is \(\partial E \cap \S^{n-1}\) and will always be denoted by \(\Sigma\).

Given \(E\subset \R^n\) and a ball \(B\subset\R^n\), let \(Q(B)=\R^{2n}\setminus(B^c\times B^c)\). Then the \(s\)-perimeter of \(E\) restricted to \(B\) is given by \begin{align*}
\Per_s(E; B)= \frac12 \iint_{Q(B)} \frac{\vert \chi_E(x)-\chi_E(y)\vert}{\vert x-y\vert^{n+s}} \dd y\dd x . 
\end{align*} We say \(E\) has locally finite \(s\)-perimeter if this quantity is finite for every ball. For a cone it suffices to check finiteness in \(B_1\), since \(\Per_s(E;B_R)=R^{n-s}\Per_s(E;B_1)\). A cone with smooth link has locally finite classical perimeter, hence locally finite \(s\)-perimeter.

Next, for \(T\in C_c^\infty(B_R;\R^n)\), let \(f_{t,T}=\id+tT\), which is a diffeomorphism for \(|t|\) sufficiently small. If \(E\) has locally finite \(s\)-perimeter, its first and second variations are \begin{align*}
\delta^j\Per_s(E;B_R)[T]=
 \frac{\dd^j}{\dd t^j}\bigg\vert _{t=0}\Per_s(f_{t,T}(E);B_R),
 \qquad j=1,2 .
\end{align*} Note, the derivatives in the above definition are well-defined. Indeed, after a change of variables, the Lipschitz continuity of \(T\) ensures that the first two derivatives of the integrand with respect to \(t\) are bounded by a constant multiple of the original integrand, uniformly for \(|t|\) sufficiently small. The claim then follows from the local finiteness of the \(s\)-perimeter and the dominated convergence theorem. We call\footnote{We use \(s\)-minimal to mean stationary
for the \(s\)-perimeter. Some authors reserve this term for local minimisers.} \(E\) \emph{\(s\)-minimal} if it has locally finite \(s\)-perimeter and \(\delta\Per_s(E;B_R)[T]=0\) for every
\(R>0\) and every \(T\in C_c^\infty(B_R;\R^n)\). An \(s\)-minimal set is \emph{stable} if \(\delta^2\Per_s(E;B_R)[T]\geq0\) for the same class of fields. 

\subsection{The Jacobi operator on a cone}
In the remainder of this subsection, \(E\) is a cone with smooth link. Let \(\tilde \chi_E=\chi_{E^c}-\chi_E\) and \(\nu\) be the outward pointing unit normal on \(\partial E \setminus \{0\}\). At \(x\in\partial E \setminus \{0\}\), its \(s\)-mean curvature is \begin{align*}
\rH_s(x)=\PV\int_{\R^n}\frac{\tilde \chi_E(y)}{\vert x-y\vert ^{n+s}}\dd y.
\end{align*} We also introduce \begin{align*}
c_s^2(x)=\int_{\partial E \setminus \{0\}} \frac{\vert \nu(x)-\nu(y)\vert ^2}{\vert x-y\vert  ^{n+s}}\dd \cH^{n-1}_y
\end{align*} which is the nonlocal analogue of the norm squared of the second fundamental form. The second integral converges absolutely and is \(-(1+s)\)-homogeneous. The negative linearisation of \(\rH_s\) is given by the \(s\)-Jacobi operator, defined as
\begin{equation}\label{eqn:s-Jacobi-op}
 \cJ_s u=\cL^s u+c_s^2u,\qquad
 \cL^s u(x)=2\PV\int_{\partial E \setminus \{0\}}
 \frac{u(y)-u(x)}{\vert x-y\vert  ^{n+s}}\dd \cH^{n-1}_y .
\end{equation} For an \(s\)-minimal stationary cone, one has
\begin{align}\label{eqn:s-Jacobi-eqn}
 \rH_s=0,\qquad \cJ_s\nu=0\qquad\text{on }\partial E \setminus \{0\},
\end{align}where the second equation holds component-wise. The first equation in~\eqref{eqn:s-Jacobi-eqn} is the Euler-Lagrange equation for the \(s\)-perimeter. The second equation is the \(s\)-Jacobi equation and follows from translation invariance of the \(s\)-perimeter. Stability of \(E\) implies~\eqref{eq:stability} (recall \(\cM=\partial E \setminus \{0\}\)), see for example \cite[Theorem 6.1]{figalli_isoperimetry_2015}.

For later use, since \(E\) is a cone, we may write \(c^2_s\) and \(\cJ_s\) over the link \(\Sigma\). Indeed, let \begin{align}
 k(\tau)=\int_0^\infty \frac{t^{n-2}}{(1-2t\tau +t^2)^{ \frac{n+s}2}}\dd t ,\qquad \tau \in [-1,1). \label{eq:defn-k}
\end{align} Then polar coordinates gives for all \(\omega \in \Sigma\), \begin{align}
 c_s^2(\omega)
 &=\int_\Sigma \vert \nu(\omega)-\nu(\theta)\vert ^2 k(\omega\cdot\theta)\dd \cH^{n-2}_\theta \label{eq:cs-on-link}
\\
 \cL^s\varphi(\omega)
 &=2\PV\int_\Sigma(\varphi(\theta)-\varphi(\omega))
  k(\omega\cdot\theta)\dd \cH^{n-2}_\theta. \nonumber
\end{align} Then symmetry gives
\begin{align*}
\int_\Sigma\varphi\cJ_s\varphi\dd \cH^{n-2}
 &=\int_\Sigma c_s^2\varphi^2\dd \cH^{n-2}
 -\iint_{\Sigma^2}(\varphi(\omega)-\varphi(\theta))^2
 k(\omega\cdot\theta)\dd \cH^{n-2}_\theta \dd \cH^{n-2}_\omega.
\end{align*} and 
\begin{align}
 \int_\Sigma\cL^s\varphi\dd \cH^{n-2} &=0\label{eqn:int-L-on-Sigma} . 
\end{align}

\subsection{An angular stability inequality}
  
The following is a nonlocal analogue of the angular stability inequality \eqref{eq:classical-angular-stability} due Tsiamis \cite[Proposition~2.10]{tsiamis2026stablesminimalconesmathbbr3} that we shall need. His setting is \(n\geq3\). We give a direct cut-off proof that also treats \(n=2\).

\begin{thm}[{\cite[Proposition~2.10]{tsiamis2026stablesminimalconesmathbbr3}}] \thlabel{thm:angular-stability-ineq}
Let \(0<s<1\) and \(n\geq2\) be an integer. Define \begin{align*}
K(\tau )&= \int_0^{+\infty}\frac{t^{n-2}\big(1-t^{-\frac{n-2-s}{2}}\big )^2}{\big (1-2\tau t+t^2\big )^{\frac{n+s}{2}}} \dd t , \qquad \tau \in [-1,1) 
\end{align*} and suppose that \(E\subset\mathbb R^n\) is a stable, \(s\)-minimal cone such that \(\partial E\setminus\{0\}\) is smooth. Then for all \(\varphi\in C^\infty(\Sigma)\) then \begin{align}
\int_\Sigma \varphi \mathcal J_s \varphi \dd \cH^{n-2}\leq \int_\Sigma \int_\Sigma  \varphi(\omega ) \varphi(\theta) K(\omega\cdot \theta) \dd \cH^{n-2}_\theta \dd \cH^{n-2}_\omega  \label{eq:angular-stability-ineq}
\end{align}
\end{thm}

\begin{proof}
Extend \(\varphi\) to a \(0\)-homogeneous function on \(\partial E \setminus \{0\}\) and let \(\eta \in C^\infty_c(\R^n\setminus \{0\})\) be radial. If \(\xi=\eta \varphi\)  then the algebraic identity \begin{align*}
(ab-cd)^2
=ac(b-d)^2+(a-c)(ab^2-cd^2)
\end{align*} and symmetry implies \begin{align*}
\iint_{\partial E\setminus \{0\}\times\partial E\setminus \{0\} }&\frac{(\xi(x)-\xi(y))^2}{\vert x-y\vert ^{n+s}}
 \dd \cH^{n-1}_y\dd \cH^{n-1}_x  \\
 &= \iint_{\partial E\setminus \{0\}\times\partial E\setminus \{0\} }\frac{ \varphi(x)\varphi(y) (\eta(x)-\eta (y))^2}{\vert x-y\vert ^{n+s}}\dd \cH^{n-1}_y\dd \cH^{n-1}_x \\
 &\qquad +\iint_{\partial E\setminus \{0\}\times\partial E\setminus \{0\} }\frac{(\varphi(x)-\varphi(y))(\eta^2(x)\varphi(x)-\eta^2(y)\varphi(y))}{\vert x-y\vert ^{n+s}}
 \dd \cH^{n-1}_y\dd \cH^{n-1}_x
\\
 &=\iint_{\partial E\setminus \{0\}\times\partial E\setminus \{0\} }\frac{ \varphi(x)\varphi(y) (\eta(x)-\eta (y))^2}{\vert x-y\vert ^{n+s}}\dd \cH^{n-1}_y\dd \cH^{n-1}_x - \int_{\partial E \setminus \{0\}} \eta^2 \varphi \cL^s\varphi \dd \cH^{n-1}
\end{align*}Hence, the stability inequality~\eqref{eq:stability} implies \begin{align*}
 \int_{\partial E\setminus \{0\}} \eta^2\varphi \cJ_s\varphi \dd \cH^{n-1} \leq \iint_{\partial E\setminus \{0\}\times\partial E\setminus \{0\} }\frac{ \varphi(x)\varphi(y) (\eta(x)-\eta (y))^2}{\vert x-y\vert ^{n+s}}\dd \cH^{n-1}_y\dd \cH^{n-1}_x.
\end{align*}Next, since \(\varphi \cJ_s\varphi\) is \(-(1+s)\)-homogeneous and \(\eta\) is radial, polar coordinates yield \begin{align*}
 \int_{\partial E\setminus \{0\}} \eta^2\varphi \cJ_s\varphi \dd \cH^{n-1}  &=  \bigg (\int_0^{+\infty}\rho^{n-s-3} \eta^2(\rho) \dd \rho  \bigg )  \int_\Sigma \varphi \cJ_s\varphi \dd \cH^{n-2}
\end{align*} and  \begin{align*}
\iint_{\partial E\setminus \{0\}\times\partial E\setminus \{0\} }&\frac{ \varphi(x)\varphi(y) (\eta(x)-\eta (y))^2}{\vert x-y\vert ^{n+s}}\dd \cH^{n-1}_y\dd \cH^{n-1}_x \\
&= \iint_{\Sigma \times \Sigma }\varphi(\omega)\varphi(\theta)\int_0^{+\infty}\int_0^{+\infty} \frac{ \rho^{n-2}\tau^{n-2} (\eta(\rho)-\eta (\tau))^2}{\vert \rho \omega -\tau \theta \vert ^{n+s}} \dd \tau\dd \rho  \dd \cH^{n-2}_\theta\dd \cH^{n-2}_\omega \\
&=\iint_{\Sigma \times \Sigma }\varphi(\omega)\varphi(\theta)\int_0^{+\infty}\int_0^{+\infty} \frac{ \rho^{n-2}\tau^{n-2} (\eta(\rho)-\eta (\tau))^2}{\big (  \rho^2+\tau^2-2\rho\tau \omega\cdot  \theta \big)  ^{ \frac{n+s}2 }} \dd \tau\dd \rho  \dd \cH^{n-2}_\theta\dd \cH^{n-2}_\omega .
\end{align*} Hence, if we define \begin{align*}
K[\eta] (t )=\int_0^{+\infty}\int_0^{+\infty} \frac{ \rho^{n-2}\tau^{n-2} (\eta(\rho)-\eta (\tau))^2}{\big (  \rho^2+\tau^2-2t\rho\tau \big)  ^{ \frac{n+s}2 }} \dd \tau\dd \rho 
\end{align*} then we have the inequality \begin{align}
\bigg (\int_0^{+\infty}\rho^{n-s-3} \eta^2(\rho) \dd \rho  \bigg )  \int_\Sigma \varphi \cJ_s\varphi \dd \cH^{n-2} \leq \iint_{\Sigma \times \Sigma }\varphi(\omega)\varphi(\theta)K[\eta]( \omega\cdot \theta ) \dd \cH^{n-2}_\theta\dd \cH^{n-2}_\omega . \label{eq:angular-stability-approx}
\end{align} 

Now, let \(\eps>0\) be small and \(\eta( \rho) = \eta_\eps( \rho) =  \rho^{-\frac{n-s-2}2}\chi_\eps ( \rho)\) where \(\chi_\eps \in C^\infty_c(0,+\infty)\) satisfies \begin{align*}
0\leq \chi_\eps \leq1, \qquad \chi_\eps =1 \text{ in }(\eps,1), \qquad \supp \chi_\eps \subset (\eps/2,2), \qquad \vert \chi_\eps'( \rho)\vert \leq \frac 4  \rho.
\end{align*} This choice of \(\eta_\eps\) is inspired by the limiting functions in the classical Hardy quotient, as in~\eqref{eq:Hardy-quotient}. Indeed, morally, we want to choose \(\eta(\rho)=\rho^{-\alpha}\) such that \(\rho^{n-s-3}\eta^2 (\rho) = \rho^{-1}\), so that \(\rho^{n-s-3}\eta ^2(\rho) \dd \rho\) is scale-invariant, as in the classical case. This gives \(\alpha = \frac{n-s-2}2\). However, this choice is inadmissible (and the integrals involving \(\eta\) equal \(+\infty\)), so to correct this we multiply by the bump function \(\chi_\eps\) and taking the limit \(\eps\to0\).

Clearly, \begin{align*}
\int_0^{+\infty}\rho^{n-s-3} \eta^2_\eps(\rho) \dd \rho  = \int_0^{+\infty}\chi^2_\eps(\rho) \frac{\dd \rho}{\rho}.
\end{align*} Since \begin{align}
\int_0^{+\infty}\chi^2_\eps(\rho) \frac{\dd \rho}{\rho} = \vert \log \epsilon \vert +O(1) \label{eq:est-chi-eps}
\end{align} as \(\epsilon\to 0\), it follows that \begin{align*}
\vert \log \epsilon \vert^{-1}\int_0^{+\infty}\rho^{n-s-3} \eta^2_\eps(\rho) \dd \rho \to 1. 
\end{align*} We claim that \begin{align*}
\vert \log \epsilon \vert^{-1} K[\eta_\eps]( t ) \leq C K(t) , \qquad \vert \log \epsilon \vert^{-1} K[\eta_\eps]( t ) \to K(t)
\end{align*} for all \(-1\leq t <1\). Since \((\omega,\theta ) \mapsto K(\omega\cdot\theta ) \in L^1(\Sigma\times \Sigma)\), the dominated convergence theorem implies \begin{align*}
\vert \log \epsilon \vert^{-1} \iint_{\Sigma \times \Sigma }\varphi(\omega)\varphi(\theta)  K[\eta_\eps](\omega\cdot\theta  )\dd \cH^{n-2}_\theta\dd \cH^{n-2}_\omega 
\to \iint_{\Sigma \times \Sigma }\varphi(\omega)\varphi(\theta) K(\omega\cdot\theta  )  \dd \tau\dd \rho  \dd \cH^{n-2}_\theta\dd \cH^{n-2}_\omega .
\end{align*} Thus, choosing \(\eta=\eta_\eps\) in~\eqref{eq:angular-stability-approx}, dividing by \(\vert \log \epsilon \vert\), and sending \(\eps\to 0\) proves the theorem. 

To prove the claim, let \begin{align*}
a_\eps = \int_0^{+\infty}   \chi_\eps^2(\rho) \frac{\dd \rho}\rho.
\end{align*} Then, we will prove that \begin{align}
0\leq K[\eta_\eps](t) -a_\eps K(t) \leq CK(t)  \label{eq:est-K-Keps}
\end{align} with \(C>0\) universal. Then, using~\eqref{eq:est-chi-eps}, the claim follows easily. To prove~\eqref{eq:est-K-Keps}, let \(\alpha= \frac{n-s-2}2\) and \begin{align*}
I_\eps (\tau )= \int_0^{+\infty} \big   (\chi_\eps(\rho)-\tau^{-\alpha}\chi_\eps (\rho\tau)\big )^2 \frac{\dd \rho}\rho 
\end{align*} With this notation, making the change of variable \(\tau \to \rho\tau\) in the inner integral of \(K[\eta_\eps](t)\) gives \begin{align}
K[\eta_\eps](t) &=\int_0^{+\infty}\int_0^{+\infty} \frac{ \rho^{-1}\tau^{n-2} (\chi_\eps(\rho)-\tau^{-\alpha}\chi_\eps (\rho\tau))^2}{\big (  1+\tau^2-2t\tau \big)  ^{ \frac{n+s}2 }} \dd \tau\dd \rho = \int_0^{+\infty} \frac{ \tau^{n-2} I_\eps (\tau)}{\big (  1+\tau^2-2t\tau \big)  ^{ \frac{n+s}2 }} \dd \tau. \label{eq:K-eps-identity}
\end{align} Now we estimate \(I_\eps(\tau)\). By expanding the square and using the invariance of \(\dd\rho /\rho\) under dilations, we have \begin{align*}
I_\eps (\tau )&=a_\eps - 2\tau^{-\alpha} \int_0^{+\infty} \chi_\eps(\rho)\chi_\eps (\rho\tau) \frac{\dd \rho}\rho+\tau^{-2\alpha} \int_0^{+\infty} \chi_\eps^2 (\rho\tau) \frac{\dd \rho}\rho\\
&= (1+\tau^{-2\alpha})a_\eps - 2\tau^{-\alpha} \int_0^{+\infty} \chi_\eps(\rho)\chi_\eps (\rho\tau) \frac{\dd \rho}\rho. 
\end{align*} Similarly, \begin{align*}
\int_0^{+\infty} \big   (\chi_\eps(\rho)-\chi_\eps (\rho\tau)\big )^2 \frac{\dd \rho}\rho &= 2a_\eps - 2 \int_0^{+\infty} \chi_\eps(\rho)\chi_\eps (\rho\tau) \frac{\dd \rho}\rho,
\end{align*} so combining this with the previous identity, we obtain \begin{align}
I_\eps (\tau )&= (1-\tau^{-\alpha})^2 a_\eps + \tau^{-\alpha}\int_0^{+\infty} \big   (\chi_\eps(\rho)-\chi_\eps (\rho\tau)\big )^2 \frac{\dd \rho}\rho.\label{eq:Ieps-identity}
\end{align} Next, by the fundamental theorem of calculus and the Cauchy-Schwarz inequality with respect to the measure \(\dd u / u \), we have \begin{align*}
\big   \vert \chi_\eps(\rho)-\chi_\eps (\rho\tau)\big \vert &=\rho  \bigg \vert \int_1^\tau \chi_\eps'(\rho u )\dd u  \bigg \vert \leq \rho \vert \log \tau\vert ^{1/2} \bigg (\int_{\min\{1,\tau\}}^{\max\{1,\tau\} } u \big ( \chi_\eps'(\rho u )\big )^2 \dd u  \bigg )^{1/2}.
\end{align*} Hence, \begin{align*}
\int_0^{+\infty} \big   (\chi_\eps(\rho)-\chi_\eps (\rho\tau)\big )^2 \frac{\dd \rho}\rho &\leq \vert \log \tau\vert\int_0^{+\infty}\int_{\min\{1,\tau\}}^{\max\{1,\tau\} } \rho u \big ( \chi_\eps'(\rho u )\big )^2 \dd u\dd \rho .
\end{align*} Then Tonelli's theorem, the change of variable \(\rho \to u^{-1}\rho\), and the fact \begin{align*}
\int_0^{+\infty}   \rho\big ( \chi_\eps'(\rho  )\big )^2 \dd \rho \leq C
\end{align*} implies  \begin{align*}
\int_0^{+\infty} \big   (\chi_\eps(\rho)-\chi_\eps (\rho\tau)\big )^2 \frac{\dd \rho}\rho &\leq \vert \log \tau\vert\int_{\min\{1,\tau\}}^{\max\{1,\tau\} }\int_0^{+\infty}   \rho\big ( \chi_\eps'(\rho  )\big )^2 \dd \rho \frac{\dd u }u\\
&= \vert \log \tau\vert^2 \int_0^{+\infty}   \rho\big ( \chi_\eps'(\rho  )\big )^2 \dd \rho \\
&\leq C \vert \log \tau\vert^2.
\end{align*} Hence, using~\eqref{eq:Ieps-identity}, we obtain \begin{align*}
(1-\tau^{-\alpha})^2 a_\eps \leq I_\eps (\tau )\leq  (1-\tau^{-\alpha})^2 a_\eps +C \tau^{-\alpha}\vert \log \tau \vert^2.
\end{align*} Furthermore, since \(\alpha\neq 0\), \(\tau^{-\alpha}\vert \log \tau \vert^2 \leq C (1-\tau^{-\alpha})^2\), so \begin{align*}
a_\eps (1-\tau^{-\alpha})^2 \leq I_\eps (\tau )&\leq (C+a_\eps) (1-\tau^{-\alpha})^2. 
\end{align*}Thus,~\eqref{eq:K-eps-identity} implies \begin{align*}
K[\eta_\eps](t) &\leq (C+a_\eps) \int_0^{+\infty} \frac{ \tau^{n-2} (1-\tau^{-\alpha})^2 }{\big (  1+\tau^2-2t\tau \big)  ^{ \frac{n+s}2 }} \dd \tau =  (C+a_\eps) K(t)
\end{align*} and \(K[\eta_\eps](t) \geq a_\eps K(t)\) which proves~\eqref{eq:est-K-Keps}.
\end{proof}

\section{Lower bound for the measure of the link of an \(s\)-minimal set}

The purpose of this section is to prove \thref{thm:measure-link-est}. To prove~\eqref{thm:measure-link-est}, we make use of the Caffareli-Silvestre extension \cite{caffarelli_extension_2007}. For the extension, we write \(X =(x,x_{n+1})\in \R^{n+1}_+ = \R^n\times (0,+\infty)\). Then, given a measurable set \(E\subset\R^n\), we define the extenion function of \(E\) by \begin{align*}
U_E(X) &= \int_{\R^n} \tilde \chi_E(y) P_s(x-y,x_{n+1})\dd y
\end{align*} where \(P_s\) is the Poisson kernel defined by \begin{align}
P_s(X) = \frac{c_{n,s}x_{n+1}^s }{\big (\vert x\vert^2+x_{n+1}^2 \big )^{\frac{n+s}2 }} ,  \qquad c_{n,s} = \frac{\Gamma\big ( \frac{n+s}2\big) }{ \pi^{n/2}\Gamma\big ( \frac s2\big)}. \label{eq:Poisson-kernel}
\end{align} This function is the unique weak solution in \(H^1(\overline{\R^{n+1}_+},x_{n+1}^{1-s}\dd X) \cap L^\infty(\R^{n+1}_+)\) of the Dirichlet problem \begin{align*}
\begin{PDE}
\div (x_{n+1}^{1-s} \nabla V) &=0, &\text{in } \R^{n+1}_+ \\
V&= \tilde \chi_E, &\text{on }\partial \R^{n+1}_+ .
\end{PDE}
\end{align*} 

Next, let \(\tilde B_\rho(x_0,0)^+ = \tilde B_\rho(x_0,0) \cap \R^{n+1}_+\) and \(\tilde B_\rho(x_0,0)\) is the ball in \(\R^{n+1}\) centred at \((x_0,0)\) with radius \(\rho>0\). Associated to \(E\) is the normalised energy function \begin{align*}
\Phi_s(E,x_0,\rho) = \frac 1 {\rho^{n-s}} \int_{\tilde B_\rho(x_0,0)^+} z^{1-s}\vert \nabla U_E\vert^2 \dd X .
\end{align*}Note, that if \(0\in \partial E\) then \(E\) has locally finite \(s\) perimeter if and only if \(\Phi_s(E,0,\rho)<+\infty\) for all \(\rho>0\). For an \(s\)-minimal set, the normalised energy is non-decreasing in \(\rho\) provided the centre is on \(\partial E\), see \cite[Theorem 3.4]{caselli_fractional_2024}. This is the nonlocal analogue of the classical monotonicity formula for minimal surfaces, see, for example, \cite[Proposition 1.12]{colding_course_2011}. Our first lemma is an application of the monotonicity of the normalised energy and is already known in the literature. We state it here for the reader's convenience. 

\begin{lem}[{\cite[Lemma 6.22]{millot_asymptotics_2019}}] \thlabel{thm:lower-estimate-Phi}
Let \(E\subset \R^n\) be an \(s\)-minimal cone such that \(\partial E\setminus \{0\}\) is smooth. Then \(\Phi_s(E,0,1) \geq \Phi_s(\R^n_+,0,1) \) with equality if and only if \(E\) is a halfspace.
\end{lem}

\begin{proof}
Apply \cite[Lemma 6.22]{millot_asymptotics_2019} with fractional parameter \(s/2\), observing that by \cite[(6.3)-(6.4)]{millot_asymptotics_2019} the extension \(U\) is a nonlocal stationary cone in the sense of \cite[Definition 6.15]{millot_asymptotics_2019}.
\end{proof}

We next compare the same two energies in \thref{thm:lower-estimate-Phi} in the opposite direction, at the expense of a factor depending on the measure of the link. This estimate holds for all cones without a curvature assumption.

\begin{prop} \thlabel{thm:upper-estimate-Phi}
Let \(E\subset \R^n\) be a cone such that \(\partial E\setminus \{0\}\) is smooth. Then \begin{align*}
\Phi_s(E,0,1) \leq \frac{ \cH^{n-2}(\Sigma)}{ \cH^{n-2}(\S^{n-2})}\Phi_s(\R^n_+,0,1).
\end{align*}
\end{prop}

The key observation is that the two endpoints of an arc can lie in different phases only if the arc meets \(\Sigma\). We count all intersections by a spherical Crofton formula, in the spirit of \cite{santalo_integral_1942}, given by \thref{thm:Crofton-formula} below. An equator is special because the shorter arc joining two points off the equator can meet it at most once. 

In the proof of \thref{thm:Crofton-formula}, we use the following notation: given \(\omega\in \S^{n-1}\), the tangent space at \(\omega\) is denoted (as usual) by \begin{align*}
T_\omega \S^{n-1} &= \{v \in \R^n \text{ s.t. } \omega \cdot v =0 \} = \omega^\perp.
\end{align*} In particular, we treat \(T_\omega \S^{n-1}\) as a subset of \(\R^n\). Then the unit sphere in the tangent space at \(\omega\), the tangent bundle, and the unit tangent bundle are given by \begin{align*}
T_\omega^1 \S^{n-1}&=   \{v \in \S^{n-1 }\text{ s.t. } \omega \cdot v =0 \} = \S^{n-1} \cap \omega^\perp; \\
T\S^{n-1} &=\{(\omega,v) \in \R^{2n} \text{ s.t. } \omega\in \S^{n-1}, v\in T_\omega \S^{n-1}\}; \text{ and} \\
T^1 \S^{n-1}&= \{(\omega,v) \in \R^{2n} \text{ s.t. } \omega\in \S^{n-1}, v\in T_\omega^1 \S^{n-1}\}
\end{align*}respectively.

\begin{lem} \thlabel{thm:Crofton-formula}
Let \(E \subset \R^n\) be a cone with smooth boundary away from the origin and let \(\Sigma = \partial E \cap \S^{n-1}\). Given \(\omega \in \S^{n-1}\) and \(v\in T^1_\omega \S^{n-1}\), let \(\gamma_{\omega,v}(t) = \omega \cos t + v \sin t\) be the geodesic from \(\omega\) in the direction \(v\). Then \begin{align*}
\int_{\S^{n-1}}\int_{T^1_\omega \S^{n-1} } \vert \tilde \chi_E(\omega)-\tilde \chi_E(\gamma_{\omega,v}(t) ) \vert^2 \dd \cH^{n-2}_v \dd \cH^{n-1}_\omega \leq \frac{4\cH^{n-1}(\S^{n-1}) }{\pi}  t \cH^{n-2}(\Sigma)
\end{align*} for all \(t\in (0,\pi)\). 
\end{lem}

\begin{proof}
Let \begin{align*}
N_t (\omega,v) = \cH^0 \big ( \{\tau \in (0,t) \text{ s.t. } \gamma_{\omega,v}(\tau ) \in \Sigma\} \big ),
\end{align*} that is, the number of times the graph of \( \gamma_{\omega,v}\vert_{(0,t)}\) crosses \(\Sigma\). Since \begin{align*}
\vert \tilde \chi_E(\omega)-\tilde \chi_E( \theta ) \vert^2 = \begin{cases}
4, &\text{if } (\omega, \theta ) \in \big [(E\times E^c)\cup(E^c\times E) \big ]\cap \S^{n-1} \\
0, &\text{if } (\omega, \theta ) \in \big [(E\times E)\cup(E^c\times E^c) \big ]\cap \S^{n-1}
\end{cases}
\end{align*} and \(\gamma_{\omega,v}\) must cross \(\Sigma\) at least once to go from \(E\) to \(E^c\) (or vice-versa), it follows that \begin{align*}
\vert \tilde \chi_E(\omega)-\tilde \chi_E(\gamma_{\omega,v}(t) ) \vert^2 \leq 4N_t (\omega,v)
\end{align*}for almost every \(\omega \in \S^{n-1}\) and \(v\in T^1_\omega \S^{n-1} \). We claim that \begin{align}
\int_{\S^{n-1}}\int_{T^1_\omega \S^{n-1} } N_t (\omega,v) \dd \cH^{n-2}_v \dd \cH^{n-1}_\omega = \frac{\cH^{n-1}(\S^{n-1}) }{\pi}  t \cH^{n-2}(\Sigma). \label{eq:int-Nt}
\end{align} Once the claim is proven, the lemma follows immediately.

To prove the claim, consider the projection \(p:T^1\S^{n-1}\subset \R^{2n}\to \R^n\) given by \(p(\omega,v)=\omega\). Since \begin{align*}
\big ( T_{(\omega,v)} T^1 S^{n-1}\big )^\perp = \operatorname{span} \{(\omega,0),(0,v),(v,\omega)\}
\end{align*} the orthogonal projection of \((\xi,0)\) onto \(T_{(\omega,v)} T^1 S^{n-1}\) is given by \begin{align*}
(\dd p)^\ast (\xi,0) = (\xi,0) - \frac 12 (\xi \cdot v) (v,\omega), \qquad \xi \in T_\omega \S^{n-1}.
\end{align*} If follows that \begin{align*}
\dd p(\mathrm dp)^*
=I-\frac12v\otimes v
\quad\text{on }T_\omega\mathbb S^{n-1},
\end{align*} and so \begin{align*}
Jp=\sqrt{\det\left(I-\frac12v\otimes v\right)}
=\frac1{\sqrt2}.
\end{align*} Hence, the co-area formula gives \begin{align*}
I = \frac 1 {\sqrt{2}} \int_{T^1\S^{n-1}}  N_t (\omega,v)\dd \cH^{2n-3}_{(\omega,v)}. 
\end{align*}  

Next, let \begin{align*}
U= \{(\omega,v) \in T^1\S^{n-1} \text{ s.t. } \omega \in \Sigma\} = p^{-1}(\Sigma).
\end{align*} Note carefully, \(U\) is not the unit tangent bundle of \(\Sigma\) since tangent vectors \(v\) are not necessarily in \(T^1_\omega\Sigma\). Then we define \begin{align*}
F : U \times (0,t) &\to T^1 \S^{n-1}, \\
 (\omega , v, \tau ) &\mapsto R_\tau(\omega,v ):= (\omega \cos \tau - v \sin \tau, \omega \sin \tau + v \cos \tau ).
\end{align*} Notice that \(F(\omega , v, \tau )=(\gamma_{\omega,v}(-\tau),\gamma_{\omega,v}'(-\tau))\), so geometrically, \(F\) takes a point \(\omega\in \Sigma\), a vector tangent to \(\S^{n-1}\) at \(\omega\), and a time \(\tau\) then flows \(\omega\) \emph{backwards} along the corresponding geodesic for time \(\tau\) and parallel transports \(v\) backwards along the same geodesic. Observe that \(F (\omega , v, \tau ) = (\tilde \omega, \tilde v)\) if and only if \(\omega = \gamma_{\tilde\omega,\tilde v}(\tau)\) and \(v = \gamma_{\tilde\omega,\tilde v}'(\tau)\), so  \(\cH^0 \big ( F^{-1}(\omega,v) \big ) = N_t(\omega,v)\). Hence, it follows that  \begin{align*}
I &= \frac 1 {\sqrt 2 }\int_{T^1\S^{n-1}}  \cH^0 \big ( F^{-1}(\omega,v) \big ) \dd \cH^{2n-3}_{(\omega,v)} .
\end{align*} Since \(U\times(0,t)\) and \(W\) both have dimension \(2n-3\), the area formula gives
\begin{align*}
 I=\frac1{\sqrt2}\int_U\int_0^t JF(\omega,v,\tau)\dd\tau\dd\cH^{2n-4}_{(\omega,v)}.
\end{align*}

To compute \(JF\), fix \((\omega,v)\in U\). Since \(E\) is a cone, \(\nu(\omega)\) is a unit normal to \(\Sigma\) in \(\S^{n-1}\). We have that
\begin{align*}
(\mathrm dp)^*\nu(\omega)=(\nu(\omega),0)-\frac 12(v\cdot\nu(\omega))(v,\omega),
 \qquad \vert (\mathrm dp)^*\nu(\omega)\vert^2=1-\frac12 (v\cdot\nu(\omega))^2 \geq\frac12.
\end{align*}
As \(U=p^{-1}(\Sigma)\), a vector \(\xi\in T_{(\omega,v)}T^1\S^{n-1}\) is tangent to \(U\) precisely when
\(\xi\cdot (\mathrm dp)^*\nu(\omega)=\mathrm dp(\xi)\cdot\nu(\omega)=0\).
Thus \((\mathrm dp)^*\nu(\omega)\) is a normal to \(U\) in \(T^1\S^{n-1}\).
Writing \(z=(-v,\omega)\in T_{(\omega,v)}T^1\S^{n-1}\), we have
\begin{align*}
 \mathrm dF_{(\omega,v,\tau)}(\xi,s)=R_\tau(\xi+s z),
 \qquad (\xi,s)\in T_{(\omega,v)}U\times\R.
\end{align*}
Composing with \(R_{-\tau}\) preserves the absolute determinant and gives the map \((\xi,s)\mapsto\xi+s z\). This map fixes the directions tangent to \(U\), so only the component of \(z\) along \((\mathrm dp)^*\nu(\omega)\) contributes to the determinant. Hence,
\begin{align*}
 JF(\omega,v,\tau)=\frac{\vert z\cdot (\mathrm dp)^*\nu(\omega)\vert}{\vert (\mathrm dp)^*\nu(\omega)\vert}
 =\frac{\vert v\cdot\nu(\omega)\vert}{\sqrt{1-\frac12\vert v\cdot\nu(\omega)\vert^2}}.
\end{align*}

To decompose the volume measure on \(U\), consider \(p_\Sigma=p\vert_U:U\to\Sigma\).
Since \(K:=\ker\mathrm dp\) is contained in \(T_{(\omega,v)}U\), we have \(K=\ker\mathrm dp_\Sigma\).
Let \(K^\perp\) denote the orthogonal complement of \(K\) in \(T_{(\omega,v)}T^1\S^{n-1}\).
Taking \(\frac{(\mathrm dp)^*\nu(\omega)}{\vert (\mathrm dp)^*\nu(\omega) \vert}\) and \(\nu(\omega)\) as the last unit vectors in the domain and target, respectively, we obtain
\begin{align*}
 \mathrm dp\vert_{K^\perp}
 =\begin{pmatrix}
 \mathrm dp_\Sigma\vert_{K^\perp\cap T_{(\omega,v)}U} & *\\
 0 & \vert (\mathrm dp)^*\nu(\omega) \vert
 \end{pmatrix}.
\end{align*}
Indeed, \(\mathrm dp\) maps \(T_{(\omega,v)}U\) into \(T_\omega\Sigma\), and \begin{align*}
\nu(\omega)\cdot\mathrm dp\bigg (\frac{(\mathrm dp)^*\nu(\omega) }{\vert (\mathrm dp)^*\nu(\omega) \vert} \bigg )=(\mathrm dp)^*\nu(\omega) \cdot\frac{(\mathrm dp)^*\nu(\omega) }{\vert (\mathrm dp)^*\nu(\omega) \vert}=\vert (\mathrm dp)^*\nu(\omega) \vert.
\end{align*}
Taking absolute determinants gives
\begin{align*}
 Jp=\vert q\vert Jp_\Sigma,\qquad
 Jp_\Sigma=\frac{1}{\sqrt2\,\vert (\mathrm dp)^*\nu(\omega) \vert}=\frac{1}{\sqrt{2-(v \cdot \nu(\omega))^2}}.
\end{align*}
The coarea formula for \(p_\Sigma\) therefore gives
\begin{align*}
 \dd\cH^{2n-4}_{(\omega,v)}
 =\sqrt{2-\vert v\cdot\nu(\omega)\vert^2}\,\dd\cH^{n-2}_v\dd\cH^{n-2}_\omega.
\end{align*}
Since \(JF/\sqrt2=\vert v\cdot\nu(\omega)\vert Jp_\Sigma\), we obtain
\begin{align*}
 I&=t\int_U\vert v\cdot\nu(\omega)\vert Jp_\Sigma\dd\cH^{2n-4}_{(\omega,v)}\\
 &=t\int_\Sigma\int_{T^1_\omega\S^{n-1}}\vert v\cdot\nu(\omega)\vert
 \dd\cH^{n-2}_v\dd\cH^{n-2}_\omega
 =\frac{\cH^{n-1}(\S^{n-1})}{\pi}\,t\,\cH^{n-2}(\Sigma).
\end{align*}
For the last equality, project each hemisphere of \(T^1_\omega\S^{n-1}\) with pole \(\pm\nu(\omega)\) orthogonally onto the unit ball in \(T_\omega\Sigma\).
The Jacobian is \(\vert v\cdot\nu(\omega)\vert\), so the inner integral is twice the volume of the unit ball in \(\R^{n-2}\), namely \(\cH^{n-1}(\S^{n-1})/\pi\).
When \(n=2\), each of the two points of the fibre contributes one.
This proves~\eqref{eq:int-Nt}.
\end{proof}

Now, we give the proof of \thref{thm:upper-estimate-Phi}.

\begin{proof}[Proof of \thref{thm:upper-estimate-Phi}]
We claim that \begin{align*}
\Phi_s(E,0,1) = \int_{\S^{n-1} } \int_{\S^{n-1} }  \vert \tilde \chi_E(\omega)-\tilde \chi_E(\theta ) \vert^2 h(\omega\cdot\theta) \dd \cH^{n-1}_\theta \dd \cH^{n-1}_\omega 
\end{align*} where \begin{align*}
h(\tau ) =\frac{sc_{n,s}}{2(n-s)} \int_0^{+\infty} \frac{t^{n-1}}{ (1 - 2 t \tau +t^2 )^{ \frac{n+s}2 } }\dd t , \qquad \text{for all }-1 \leq \tau <1.
\end{align*} Once the claim has been proven, we make the change of coordinates \(\theta = \omega \cos t + v \sin t\) in the inner integral where the new variables are \((v,t) \in T^1_\omega \S^{n-1} \times (0,\pi)\). This gives \begin{align}
\Phi_s(E,0,1) = \int_0^\pi\int_{\S^{n-1}  }  \int_{T^1_\omega \S^{n-1}  }  \vert \tilde \chi_E(\omega)-\tilde \chi_E(\gamma_{\omega,v}(t) ) \vert^2 h(\cos t )  (\sin t)^{n-2} \dd \cH^{n-2}_v   \dd \cH^{n-1}_\omega \dd t.\label{eq:Phi-change-variable}
\end{align} By \thref{thm:Crofton-formula}, it then follows that \begin{align*}
\Phi_s(E,0,1) \leq \frac{4\cH^{n-1}(\S^{n-1}) }{\pi}   \cH^{n-2}(\Sigma)\int_0^\pi t h(\cos t  )  (\sin t)^{n-2}  \dd t.
\end{align*} Moreover, by~\eqref{eq:Phi-change-variable} with \(E\) replaced with \(\R^n_+\) and the equality case of \thref{thm:Crofton-formula}, we also have \begin{align*}
\Phi_s(\R^n_+,0,1) = \frac{4\cH^{n-1}(\S^{n-1}) }{\pi}   \cH^{n-2}(\S^{n-2}) \int_0^\pi  t h(\cos t  )  (\sin t)^{n-2}  \dd t. 
\end{align*} Thus, \begin{align*}
\Phi_s(E,0,1) \leq \frac{\cH^{n-2}(\Sigma) }{\cH^{n-2}(\S^{n-2})} \Phi_s(\R^n_+,0,1).
\end{align*} Furthermore, equality holds precisely when the equality case of \thref{thm:Crofton-formula} holds which is equivalent to \(E\) being a halfspace. 

The claim is closely related to the paper the formula immediatley before Example 5.1 in \cite{banuelos_symmetric_2004}. In any case, to prove the claim we first prove that \begin{align}
\Phi_s(E,0,1) &= \frac{sc_{n,s}}2 \int_{B_1}\int_{\R^n} \frac{\vert \tilde \chi_E(x)-\tilde \chi_E(y)\vert^2 }{\vert x-y\vert^{n+s}} \dd y \dd x. \label{eq:Phi-thick-to-thin}
\end{align} Indeed, fix \(\eps\in (0,1)\) and write \(U=U_E\) for simplicity. Since \(\div \big ( x_{n+1}^{1-s} \nabla U \big ) = 0  \) in \(\R^{n+1}_+\), it follows that \(x_{n+1}^{1-s} \vert \nabla U \vert^2  = \div \big ( x_{n+1}^{1-s} U\nabla U \big ) \). Hence,  \begin{align}
         \int_{\tilde B_1^+\cap \{x_{n+1}>\varepsilon\}} & x_{n+1}^{1-s} \vert \nabla U \vert^2 \dd X \nonumber\\
          &= \int_{(\partial \tilde B_1)^+\cap\{x_{n+1}>\varepsilon\} } x_{n+1}^{1-s} U \partial_\nu U \dd \cH^{n}_X - \varepsilon^{1-s} \int_{B_{\sqrt{1-\eps^2}}} U(x,\varepsilon) \partial_{n+1}U(x,\varepsilon) \dd x\nonumber \\
         &= - \varepsilon^{1-s} \int_{B_{\sqrt{1-\eps^2}}} U(x,\varepsilon) \partial_{n+1}U(x,\varepsilon) \dd x \label{KZqgAlLl}
    \end{align} using that \(\partial_\nu U=0\) on \((\partial \tilde B_1)^+\) since \(E\) is a cone. Next, recalling the definition of the Poisson kernel~\eqref{eq:Poisson-kernel} and using that  \begin{align*}
    \int_{\R^n }P_s(x-y,x_{n+1}) \dd y = 1 \qquad \text{ for all }X\in \R^{n+1}_+,
    \end{align*}  we subtract \(\tilde \chi_E(x)\) then differentiate to obtain  \begin{align*}
    x_{n+1}^{1-s}  \partial_{n+1}U(X) =  x_{n+1}^{1-s}\int_{\R^n }\partial_{n+1}P_s(x-y,x_{n+1}) (\tilde \chi_E(y)-\tilde \chi_E(x)) \dd y.
    \end{align*} Next, the identity \begin{align*}
     x_{n+1}^{1-s}\partial_{n+1}P_s(x-y,x_{n+1}) &= c_{n,s} \frac{s \vert x \vert^2-n x_{n+1}^2}{\big (\vert x\vert^2+x_{n+1}^2 \big )^{\frac{n+s+2}2 }}
    \end{align*}  implies \begin{align*}
     x_{n+1}^{1-s} \vert \partial_{n+1}P_s(X) \vert &\leq   \frac C{\vert x\vert^{n+s}}. 
    \end{align*}Hence, using that \(\vert U\vert\leq 1\), we obtain \begin{align*}
     x_{n+1}^{1-s} \vert U(X) \partial_{n+1}U(X)\vert  \leq C \int_{\R^n }\frac{\vert \tilde \chi_E(y)-\tilde \chi_E(x)\vert}{\vert x-y\vert^{n+s}} \dd y .
    \end{align*} This implies that \begin{align*}
     \varepsilon^{1-s}\bigg \vert  \int_{B_{\sqrt{1-\eps^2}}} U(x,\varepsilon) \partial_{n+1}U(x,\varepsilon) \dd x\bigg \vert \leq C \Per_s(E;B_1)<+\infty, \qquad \text{for all }\eps \in (0,1).
    \end{align*}Hence, the dominated convergence theorem implies
     \begin{align*}
        \lim_{\varepsilon \to 0^+ } \bigg \{ \varepsilon^{1-s} \int_{B_{\sqrt{1-\eps^2}}} U(x,\varepsilon) \partial_{n+1}U(x,\varepsilon) \dd x \bigg \} &=   \int_{B_1} \lim_{\varepsilon \to 0^+ } \varepsilon^{1-s} U(x,\varepsilon) \partial_{n+1}U(x,\varepsilon) \dd x \\ 
        &=-\frac{sc_{n,s}}2 \int_{B_1 } \int_{\R^n} \frac{\vert \tilde \chi_E(x)- \tilde \chi_{E}(y) \vert^2}{\vert x - y \vert^{n+s} } \dd y \dd x .
    \end{align*} Sending \(\varepsilon \to 0^+\) in~\eqref{KZqgAlLl} proves~\eqref{eq:Phi-thick-to-thin}. Finally, using polar coordinates, we obtain \begin{align*}
\Phi_s(E,0,1) &= \frac{sc_{n,s}}2 \iint_{\S^{n-1}\times \S^{n-1}}\vert \tilde \chi_E(\omega)-\tilde \chi_E(\theta)\vert^2  \int_0^1\int_0^{+\infty} \frac{\rho^{n-1}\tau^{n-1}}{\vert \rho\omega -\tau\theta \vert^{n+s}} \dd \tau \dd \rho \dd \cH^{n-1}_\theta \dd \cH^{n-1}_\omega. 
\end{align*} Then the change of variable \(\tau\to \rho\tau\) in the inner integral gives \begin{align*}
\Phi_s(E,0,1) &= \frac{sc_{n,s}}2 \iint_{\S^{n-1}\times \S^{n-1}}\vert \tilde \chi_E(\omega)-\tilde \chi_E(\theta)\vert^2  \int_0^1\rho^{n-s-1}\int_0^{+\infty} \frac{\tau^{n-1}}{\vert \omega -\tau\theta \vert^{n+s}} \dd \tau \dd \rho \dd \cH^{n-1}_\theta \dd \cH^{n-1}_\omega\\
&=\frac{sc_{n,s}}{2(n-s)}\iint_{\S^{n-1}\times \S^{n-1}}\vert \tilde \chi_E(\omega)-\tilde \chi_E(\theta)\vert^2  \int_0^{+\infty} \frac{\tau^{n-1}}{\big (1+\tau^2-2 \tau \omega \cdot \theta \big) ^{ \frac{n+s}2}} \dd \tau  \dd \cH^{n-1}_\theta \dd \cH^{n-1}_\omega\\
&=\iint_{\S^{n-1}\times \S^{n-1}} \vert \tilde \chi_E(\omega)-\tilde \chi_E(\theta ) \vert^2 h(\omega\cdot\theta) \dd \cH^{n-1}_\theta \dd \cH^{n-1}_\omega 
\end{align*} as claimed. 
\end{proof}

Finally, we can give the proof of \thref{thm:measure-link-est}.

\begin{proof}[Proof of \thref{thm:measure-link-est}]
From \thref{thm:lower-estimate-Phi} and \thref{thm:upper-estimate-Phi}, we obtain \begin{align*}
\Phi_s(\R^n_+,0,1) \leq \Phi_s(E,0,1) \leq  \frac{ \cH^{n-2}(\Sigma)}{ \cH^{n-2}(\S^{n-2})}\Phi_s(\R^n_+,0,1).
\end{align*} Since \(\Phi_s(\R^n_+,0,1)>0\) (see, for example, \cite[Proposition 4.3]{thompson_density_2026}), cancelling \(\Phi_s(\R^n_+,0,1)\) implies the result. If \( \cH^{n-2}(\Sigma)= \cH^{n-2}(\S^{n-2})\) then the inequality above implies \(\Phi_s(\R^n_+,0,1) = \Phi_s(E,0,1)\) then \thref{thm:lower-estimate-Phi} implies \(E\) is a halfspace. 
\end{proof}

\section{Inequalities for \(s\)-minimal cones}

Throughout this section \(n\geq3\). In the first subsection, we give a technical estimate that we use to control the term on the right of the nonlocal angular stability inequality~\eqref{eq:angular-stability-ineq} by comparing the integral \(K\) over \(\Sigma\) with the corresponding integral over an equator. In the second subsection, we prove a Poincar\'e-type inequality for \(s\)-minimal cones involving \(\nu\) and \(c^2_s\) that we use to replace the Choi-Wang estimate in the classical case. 

\subsection{Comparison with an equator} Our first estimate is as follows.

\begin{prop} \thlabel{thm:technical-cone-est}
Let \(n\geq 3\) and suppose that \(E\subset\mathbb R^n\) is a cone such that \(\partial E\setminus\{0\}\) is smooth. Then \begin{align*}
\int_\Sigma K(\omega\cdot \theta)\dd \cH^{n-2}_\theta \leq M + \lambda c_s^2(\omega) \qquad \text{for all }\omega\in \Sigma
\end{align*} where \begin{align*}
M &= \int_{\S^{n-2}} K(\theta_1) \dd\cH^{n-2}_\theta=
\frac{2\pi^{\frac{n-1}{2}}
\big\vert \Gamma\big ( -\frac{1+s}{2}\big )\big\vert }
{\Gamma\big (\frac{n+s}{2}\big )}
\bigg(
\frac{\Gamma\big (\frac{n+s}{4}\big )}
{\Gamma\big (\frac{n-2-s}{4}\big )}
\bigg)^2 ; \text{ and} \\
\lambda &= 1- \frac{\Gamma \big (  \frac{n+s}2\big )^2 }{\Gamma(n-1) \Gamma(1+s)}.
\end{align*}
\end{prop}

We separate the proof into a comparison of the kernels and a geometric estimate. Recall \(K\) is given in \thref{thm:angular-stability-ineq} and \(k\) is given by~\eqref{eq:defn-k}. Our first estimate compares the kernels \(K\) and \(k\).

\begin{lem} \thlabel{thm:est-K-k}
For all \(-1\leq \tau <1\), we have that \(0\leq K(\tau)\leq 2\lambda k(\tau)\). 
\end{lem}

\begin{proof}
Let \(\alpha = \frac{n-2-s}2\). Recall, \begin{align*}
K(\tau) = \int_0^{+\infty}\frac{t^{n-2}\big(1-t^{-\alpha}\big )^2}{\big (1-2t\tau +t^2\big )^{\frac{n+s}{2}}} \dd t \qquad  \text{ and } \qquad k(\tau) &= \int_0^{+\infty}\frac{t^{n-2}}{\big (1-2t\tau +t^2\big )^{\frac{n+s}{2}}} \dd t .
\end{align*} Expanding the square in the definition of \(K\), we have \begin{align*}
K(\tau) &= \int_0^{+\infty}\frac{t^{n-2}\big(1-t^{-\alpha}\big )^2}{\big (1-2t\tau +t^2\big )^{\frac{n+s}{2}}} \dd t \\
&= k(\tau) - 2\int_0^{+\infty}\frac{t^{n-2-\alpha}}{\big (1-2t\tau +t^2\big )^{\frac{n+s}{2}}} \dd t + \int_0^{+\infty}\frac{t^{n-2-2\alpha}}{\big (1-2t\tau +t^2\big )^{\frac{n+s}{2}}} \dd t.
\end{align*} Then, via the change of variable \(t\to 1/t\), we have \begin{align*}
\int_0^{+\infty}\frac{t^{n-2-2\alpha}}{\big (1-2t\tau +t^2\big )^{\frac{n+s}{2}}} \dd t = \int_0^{+\infty}\frac{t^{2\alpha+s}}{\big (1-2t\tau +t^2\big )^{\frac{n+s}{2}}} \dd t =k(\tau)
\end{align*} since \(2\alpha+s=n-2\). Hence, \begin{align*}
 2k(\tau) -K(\tau)= 2\int_0^{+\infty}\frac{t^{n-2-\alpha}}{\big (1-2t\tau +t^2\big )^{\frac{n+s}{2}}} \dd t=:2j(\tau).
\end{align*} We claim that \begin{align*}
j(\tau) \geq \frac{\mathrm B \big ( \frac{n+s}2,\frac{n+s}2 \big )  }{\mathrm B  (n-1,1+s )} k(\tau) = \frac{\Gamma^2 \big ( \frac{n+s}2 \big )  }{\Gamma  (n-1)\Gamma(1+s )}k(\tau). 
\end{align*} Once the claim has been established, we complete the proof since \begin{align*}
K(\tau) = 2k(\tau)-2j(\tau) \leq 2 \bigg ( 1-\frac{\Gamma^2 \big ( \frac{n+s}2\big )  }{\Gamma  (n-1)\Gamma(1+s )}\bigg ) k(\tau)=2\lambda k(\tau).
\end{align*}

To prove the claim, write for all \(\tau \in [-1,1)\), \begin{align*}
\frac 1 {\big (1-2t\tau +t^2\big )^{\frac{n+s}{2}}} &= \frac 1 {(1+t)^{n+s}} \bigg (\frac{1-2\tau t + t^2 }{(1+t)^2} \bigg )^{-\frac{n+s} 2 } \\
&=\frac 1 {(1+t)^{n+s}} \bigg (1-\frac{2(1+\tau)t }{(1+t)^2} \bigg )^{-\frac{n+s} 2 }.
\end{align*} Hence, by the generalised binomial theorem, \begin{align*}
\frac 1 {\big (1-2t\tau +t^2\big )^{\frac{n+s}{2}}}&=\sum_{i=0}^{+\infty} \frac{a_i(\tau) t^i}{(1+t)^{n+s+2i}}
\end{align*} where \begin{align*}
a_i(\tau) = \frac 1 {i!}\bigg (\frac{n+s}2\bigg)_i \big (2(1+\tau)\big )^i \geq 0
\end{align*} and \((\cdot)_i\) is the \(i\)-th Pochhammer symbol. Then, by Tonelli's theorem and \cite[Equation 5.12.3]{olver_nist_nodate}, \begin{align*}
k(\tau) =\sum_{i=0}^{+\infty} a_i(\tau)  \int_0^{+\infty}\frac{t^{n-2+i}}{ (1+t )^{n+s+2i}} \dd t = \sum_{i=0}^{+\infty} a_i(\tau) \mathrm B (n-1+i,1+s+i)
\end{align*} and\begin{align*}
j(\tau)=\sum_{i=0}^{+\infty} a_i(\tau) \int_0^{+\infty}\frac{t^{n-2-\alpha+i}}{ (1+t )^{n+s+2i}} \dd t = \sum_{i=0}^{+\infty} a_i(\tau) \mathrm B \bigg (\frac{n+s}2 +i, \frac{n+s}2 +i\bigg ).
\end{align*} using that \(n-2-\alpha=\frac{n+s}2-1\). Next, define \begin{align*}
b_i=\frac{\mathrm B (n-1+i,1+s+i)}{\mathrm B \big (\frac{n+s}2 +i, \frac{n+s}2 +i\big )}= \frac{\Gamma(n-1+i)\Gamma(1+s+i)}{\Gamma^2\big (\frac{n+s}2 +i\big )}.
\end{align*} Replacing \(i\) with \(i+1\) in the identity above and expanding gives \begin{align*}
b_{i+1}&= \frac{\Gamma(n+i)\Gamma(2+s+i)}{\Gamma^2\big (\frac{n+s}2 +i+1\big )}\\
&=\bigg (\frac{(n-1+i)(1+s+i)}{\big (\frac{n+s}2 +i\big )^2}\bigg )\frac{\Gamma(n-1+i)\Gamma(1+s+i)}{\Gamma^2\big (\frac{n+s}2 +i\big )} \\
&= \bigg (1-\frac{\alpha^2}{\big (\frac{n+s}2 +i\big )^2}\bigg )b_i\\
&\leq b_i.
\end{align*} Hence, \(b_i\) is non-increasing. In particular,  \begin{align*}
b_i \leq b_0 =\frac{\Gamma(n-1)\Gamma(1+s)}{\Gamma^2\big (\frac{n+s}2 \big )}.
\end{align*} But \(b_i\) was the ratio of the coefficients appearing in the expansion of \(k\) and \(j\), so we conclude \begin{align*}
k(\tau) &= \sum_{i=0}^{+\infty} a_i(\tau) \mathrm B (n-1+i,1+s+i) \\
&\leq \frac{\Gamma(n-1)\Gamma(1+s)}{\Gamma^2\big (\frac{n+s}2 \big )} \sum_{i=0}^{+\infty} a_i(\tau) \mathrm B \bigg (\frac{n+s}2 +i, \frac{n+s}2 +i\bigg )\\
&=  \frac{\Gamma(n-1)\Gamma(1+s)}{\Gamma^2\big (\frac{n+s}2 \big )}  j(\tau). 
\end{align*}
\end{proof}

Our second estimate, is a geometric rearrangement inequality involving \(K\). 

\begin{lem} \thlabel{thm:K-rearrangement} Suppose that \(E\subset\mathbb R^n\) is a cone such that \(\partial E\setminus\{0\}\) is smooth. Then for all \(\omega\in \Sigma\), \begin{align*}
\int_\Sigma K(\omega \cdot \theta) \nu(\omega)\cdot \nu(\theta) \dd \cH^{n-2}_\theta \leq \int_{\S^{n-2}} K(\theta_1) \dd\cH^{n-2}_\theta. 
\end{align*}
\end{lem} 

\begin{proof}
Fix \(\omega\in \Sigma\). Since \(E\) is a cone \(\omega \cdot \nu(\omega)=0\). For \(t>0\), \(t\neq 1\), consider the tangential vector field \begin{align*}
X(\theta) = \frac{\nu(\omega)-(\nu(\omega)\cdot\theta)\theta}{\vert \omega - t \theta\vert^{n+s}}. 
\end{align*}In what follows, all derivatives are with respect to \(\theta\) (\(\omega\) will always be fixed). By a direct computation, \begin{align*}
\div_{\S^{n-1}}X(\theta) &= -\frac{\nu(\omega)\cdot\nu(\theta)}{\vert \omega - t \theta\vert^{n+s+2}}\big ((n-1)(1+t^2)-t(n-s-2) (\omega\cdot \theta)\big ). 
\end{align*}The expression in brackets is strictly positive. Consequently, if \(H= \{y\in \R^n \text{ s.t. } y\cdot \nu(\omega)<0\}\) then \begin{align*}
\div_{\S^{n-1}}X(\theta)&\begin{cases}
\geq 0, &\text{in }H \cap \S^{n-1}\\
\leq 0, &\text{in }\S^{n-1}\setminus H.
\end{cases}
\end{align*} Hence, by the divergence theorem, \begin{align*}
\int_{\Sigma} \frac{\nu(\omega)\cdot\nu(\theta)}{\vert \omega - t \theta\vert^{n+s}} \dd \cH^{n-2}_\theta  &=\int_{E\cap \S^{n-1}} \div_{\S^{n-1}} X(\theta) \dd \cH^{n-1}_\theta .
\end{align*} Then \begin{align*}
\int_{E\cap \S^{n-1}} \div_{\S^{n-1}} X(\theta) \dd \cH^{n-1}_\theta &= \int_{(E\cap \S^{n-1})\cap H } \div_{\S^{n-1}} X(\theta) \dd \cH^{n-1}_\theta+ \int_{(E\cap \S^{n-1})\setminus H } \div_{\S^{n-1}} X(\theta) \dd \cH^{n-1}_\theta\\
&\leq \int_{(E\cap \S^{n-1})\cap H } \div_{\S^{n-1}} X(\theta) \dd \cH^{n-1}_\theta\\
&\leq \int_{H\cap \S^{n-1}} \div_{\S^{n-1}} X(\theta) \dd \cH^{n-1}_\theta\\
&=\int_{\partial H \cap \S^{n-1}} \frac{ \dd \cH^{n-2}_\theta }{\vert \omega - t \theta\vert^{n+s}},
\end{align*} so \begin{align*}
\int_{E\cap \S^{n-1}} \div_{\S^{n-1}} X(\theta) \dd \cH^{n-1}_\theta\leq \int_{\partial H \cap \S^{n-1}} \frac{ \dd \cH^{n-2}_\theta }{\vert \omega - t \theta\vert^{n+s}} 
\end{align*}Multiplying by \(t^{n-2} \big ( 1 - t^{- \frac{n-s-2}2} \big )^2 \) and integrating \(t\) over \((0,+\infty)\), we obtain \begin{align*}
\int_\Sigma K(\omega \cdot \theta) \nu(\omega)\cdot \nu(\theta) \dd \cH^{n-2}_\theta \leq \int_{\partial H \cap \S^{n-1}} K(\omega \cdot \theta) \dd\cH^{n-2}_\theta.
\end{align*} Since \(\omega \in \partial H \cap \S^{n-1}\), a rotation gives the result. 
\end{proof}

We now give the proof of \thref{thm:technical-cone-est}.

\begin{proof}[Proof of \thref{thm:technical-cone-est}]
By \thref{thm:K-rearrangement} (recalling the definition of \(M\) in the statement of \thref{thm:technical-cone-est}), we have \begin{align*}
\int_\Sigma K(\omega\cdot \theta)\dd \cH^{n-2}_\theta &= \int_\Sigma K(\omega\cdot \theta)\nu(\omega)\cdot \nu(\theta)\dd \cH^{n-2}_\theta  + \int_\Sigma K(\omega\cdot \theta)(1-\nu(\omega)\cdot \nu(\theta))\dd \cH^{n-2}_\theta \\
&\leq M+\int_\Sigma K(\omega\cdot \theta)(1-\nu(\omega)\cdot \nu(\theta))\dd \cH^{n-2}_\theta.
\end{align*} Then \thref{thm:est-K-k} and the formula for \(c_s\) on the link~\eqref{eq:cs-on-link}, we have \begin{align*}
\int_\Sigma K(\omega\cdot \theta)\dd \cH^{n-2}_\theta &\leq M+\lambda\int_\Sigma k(\omega\cdot \theta)\vert \nu(\omega)- \nu(\theta)\vert^2\dd \cH^{n-2}_\theta =  M+\lambda c_s^2(\omega).
\end{align*}
\end{proof}

\subsection{A Poincar\'e inequality for the normal}
 We prove the following Poincar\'e inequality for the outward pointing unit normal on cones.

\begin{prop} \thlabel{thm:Poincare-ineq}
Let \(E\subset\mathbb R^n\) is a cone such that \(\partial E\setminus\{0\}\) is smooth. If \begin{align*}
\bar \nu = \fint_{\Sigma} \nu \dd \cH^{n-2}
\end{align*} then \begin{align*}
\int_\Sigma\vert \nu - \bar \nu\vert ^2 \dd \cH^{n-2}
\leq
\frac{\Gamma(n+s)}
{2\cH^{n-2}(\Sigma )
\Gamma(n-1)\Gamma(1+s)}
\int_\Sigma c_s^2 \dd \cH^{n-2}.
\end{align*} In particular, if \(E\) is \(s\)-minimal then \begin{align*}
\int_\Sigma\vert \nu - \bar \nu\vert ^2 \dd \cH^{n-2}
\leq
\frac{\Gamma(n+s)}
{2\cH^{n-2}(\S^{n-2})
\Gamma(n-1)\Gamma(1+s)}
\int_\Sigma c_s^2 \dd \cH^{n-2}.
\end{align*}
\end{prop}

\begin{proof}
 Since \begin{align*}
k(\tau) &= \int_0^{+\infty} \frac{\rho^{n-2}}{(1+\rho^2-2\rho \tau )^{\frac{n+s}2}}\dd \rho\geq \int_0^{+\infty} \frac{\rho^{n-2}}{(1+\rho)^{n+s}}\dd \rho =\frac{\Gamma(n-1)\Gamma(1+s)}{\Gamma(n+s)}
\end{align*} using \cite[Equation 5.12.3]{olver_nist_nodate}, it from follows~\eqref{eq:cs-on-link} that \begin{align*}
\int_\Sigma c_s^2 \dd \cH^{n-2} &\geq \frac{\Gamma(n-1)\Gamma(1+s)}{\Gamma(n+s)}\iint_{\Sigma\times \Sigma}\vert \nu(\omega)- \nu(\theta )\vert^2\dd \cH^{n-2}_\theta\dd \cH^{n-2}_\omega \\
 &= \frac{2\Gamma(n-1)\Gamma(1+s)\cH^{n-2}(\Sigma) ^2 }{\Gamma(n+s)}(1-\vert  \bar \nu \vert^2 )\\
&=\frac{2\Gamma(n-1)\Gamma(1+s) \cH^{n-2}(\Sigma)}{\Gamma(n+s)}\int_{\Sigma}\vert \nu- \bar \nu\vert^2\dd \cH^{n-2}. 
\end{align*} Finally, \thref{thm:measure-link-est} completes the proof. 
\end{proof}

\section{Three-dimensional flatness}

Write \(M\) and \(\lambda\) as in \thref{thm:technical-cone-est}. Set \begin{align}
A_{n,s} = \frac{M}{2\cH^{n-2}(\S^{n-2})} \cdot \frac{\Gamma(n+s)}{\Gamma(n-1)\Gamma(1+s)} \text{ and } B_{n,s}=1-2\lambda \label{eq:defn-A-B}
\end{align}To prove \thref{thm:classification-R3}, we show that the inequality \(A_{n,s}< B_{n,s}\) is sufficient to force flatness and verify this inequality for \(n=3\). 

\begin{proof}[Proof of \thref{thm:classification-R3}]
We complete the proof for \(n\geq 3\) and only specalise to the case \(n=3\) at the end. Let \(\Sigma = \partial E \cap \S^{n-1}\) and \begin{align*}
\bar \nu = \fint_{\Sigma} \nu \dd \cH^{n-2}, \qquad \varphi (x) = 1-  \bar \nu \cdot \nu(x) = \frac 12 \fint_\Sigma \vert \nu(x)-\nu(\theta)\vert^2 \dd \cH^{n-2}_\theta 
\end{align*} In particular, \(0\leq \varphi \leq 2\). The \(s\)-Jacobi equation~\eqref{eqn:s-Jacobi-eqn} gives \(\cJ_s\varphi = \cJ_s1 = c_s^2\) on \(\Sigma\). Integrating over \(\Sigma\) and using~\eqref{eqn:int-L-on-Sigma}, we obtain \begin{align}
\int_\Sigma c_s^2   \dd \cH^{n-2} = \int_\Sigma  \cJ_s\varphi \dd \cH^{n-2}  =\int_\Sigma c_s^2\varphi  \dd \cH^{n-2} = \int_\Sigma \varphi\cJ_s\varphi  \dd \cH^{n-2}. \label{eq:int-phi-jphi}
\end{align} By Young's inequality and symmetry, we have \begin{align*}
\int_\Sigma \int_\Sigma  \varphi(\omega ) \varphi(\theta) K(\omega\cdot\theta) \dd \cH^{n-2}_\theta \dd \cH^{n-2}_\omega  &\leq \frac 12 \int_\Sigma \int_\Sigma \big (  \varphi^2(\omega )+\varphi^2(\theta ) \big)K(\omega\cdot\theta) \dd \cH^{n-2}_\theta \dd \cH^{n-2}_\omega \\
&= \int_\Sigma   \varphi^2 (\omega ) \int_\Sigma K(\omega,\theta) \dd \cH^{n-2}_\theta \dd \cH^{n-2}_\omega .
\end{align*} Hence, from \thref{thm:angular-stability-ineq}, we have\begin{align*}
\int_\Sigma c_s^2\dd \cH^{n-2}\leq \int_\Sigma   \varphi^2 (\omega ) \int_\Sigma K(\omega\cdot \theta) \dd \cH^{n-2}_\theta \dd \cH^{n-2}_\omega.
\end{align*} Furthermore, \thref{thm:technical-cone-est}, \(\varphi \leq 2\), and~\eqref{eq:int-phi-jphi} imply \begin{align*}
\int_\Sigma c_s^2\dd \cH^{n-2}& \leq M \int_\Sigma   \varphi^2 \dd \cH^{n-2} + \lambda \int_\Sigma c_s^2  \varphi^2  \dd \cH^{n-2}\\
&\leq M \int_\Sigma   \varphi^2 \dd \cH^{n-2} + 2 \lambda \int_\Sigma c_s^2  \varphi  \dd \cH^{n-2} \\
&=M \int_\Sigma   \varphi^2 \dd \cH^{n-2} + 2 \lambda \int_\Sigma c_s^2    \dd \cH^{n-2}.
\end{align*} Hence, rearranging yields and using that \(B_{n,s}=1-2\lambda \), we obtain \begin{align}
B_{n,s}  \int_\Sigma c_s^2 \dd \cH^{n-2}  \leq M \int_\Sigma \varphi^2 \dd \cH^{n-2} . \label{eq:c_s-to-phi-ineq}
\end{align} Next, for the right-hand term, we use that \(\varphi^2 = \big ( \nu \cdot (\nu-\bar \nu) \big )^2  \leq \vert \nu-\bar \nu\vert^2\) and \thref{thm:Poincare-ineq} to conclude \begin{align*}
B_{n,s}  \int_\Sigma c_s^2 \dd \cH^{n-2}  \leq M \int_\Sigma \vert \nu-\bar \nu\vert^2 \dd \cH^{n-2} \leq A_{n,s} \int_\Sigma c_s^2 \dd \cH^{n-2}
\end{align*} Thus, if \(A_{n,s}< B_{n,s}\) then we conclude that \(c_s^2 =0\), that is, \(E\) is a halfspace. When \(n=3\), we prove in \thref{thm:est-constants} that \(A_{3,s}< B_{3,s}\) which completes the proof.
\end{proof}

\begin{remark}Although we demonstrate that all the steps in the proof of \thref{thm:classification-R3} above are valid for all \(n\geq 3\), we prove in \thref{thm:est-constants} that \(A_{n,s}> B_{n,s}\) when \(n\geq 4\) and \(s\in (0,1)\), so we are unable to conclude a classification in higher dimensions.
\end{remark}

\appendix

\section{Evaluation of constants} \label{sec:constants}

In this appendix, we give explicit estimates for some of the universal constants appearing in the article. We begin by evaluating \(M\). 

\begin{lem} \thlabel{thm:value-M}
Let \(n\geq 2\) and \begin{align*}
M =  \int_{\S^{n-2}} K(\theta_1) \dd\cH^{n-2}_\theta
\end{align*} as in \thref{thm:technical-cone-est}. Then \begin{align*}
M= \frac{2\pi^{\frac{n-1}{2}}
\big\vert \Gamma\big ( -\frac{1+s}{2}\big )\big\vert }
{\Gamma\big (\frac{n+s}{2}\big )}
\bigg(
\frac{\Gamma\big (\frac{n+s}{4}\big )}
{\Gamma\big (\frac{n-2-s}{4}\big )}
\bigg)^2 .
\end{align*}
\end{lem}

\begin{proof}
Splitting the integral defining \(K\) at \(t=1\) and making the change of variables \(t\mapsto 1/t\) in the second integral, we obtain \begin{align*}
K(\tau) = 2\int_0^1 \frac{t^s \big (1-t^{\frac{n-s-2}2}\big)^2}{(1+t^2-2t\tau)^{\frac{n+s}2}}\dd t .
\end{align*}Consequently, by Tonelli's theorem \begin{align*}
 M= 2\int_0^1 t^s \big (1-t^{\frac{n-s-2}2}\big)^2 \int_{\S^{n-2}}\frac{\dd\cH^{n-2}_\theta}{(1+t^2-2t\theta_1)^{\frac{n+s}2}}\dd t  
\end{align*} This is precisely the constant \(\cC_{N,\sigma ,p}\) in \cite[Equations (1.4)-(1.5)]{frank_non-linear_2008} with \(N=n-1\), \(\sigma = \frac{1+s}2\), and \(p=2\). Consequently,  \cite[Equation (1.6)]{frank_non-linear_2008} gives the result\footnote{In the published version \cite{frank_non-linear_2008} there is a typo in Equation 1.6. The corrected formula can be found in the ArXiv version: \url{https://arxiv.org/pdf/0803.0503}}. 
\end{proof}

Now, we estimate \(A_{n,s}\) and \( B_{n,s}\). We show that when \(n=3\), they satisfy the correct inequality to conclude \thref{thm:classification-R3}, but they do not satisfy the appropriate inequality in higher dimensions.

\begin{prop} \thlabel{thm:est-constants}
Let \(0<s<1\) and \(n\geq 3\). Let  \(A_{n,s}, B_{n,s}\) be defined as in~\eqref{eq:defn-A-B}, and \(M,\lambda\) defined as in \thref{thm:technical-cone-est}. Then we have the following estimates: \begin{enumerate}[(a)]
\item When \(n=3\), \begin{align*}
M < \frac{2\pi }{(1+s)(2+s)} \text{ and } \lambda < 1 - \frac \pi 4 .
\end{align*} In particular, \begin{align*}
A_{3,s}<  \frac \pi 2-1  <B_{3,s}
\end{align*}
\item For all \(n\geq 4\), \begin{align*}
 B_{n,s}<1<A_{n,s}.
\end{align*}
\end{enumerate}
\end{prop}

\begin{proof}
For (a), let \begin{align*}
\psi (t) = \frac{\dd }{\dd t} \log \Gamma(t)
\end{align*} be the digamma function. The digamma function is a strictly increasing, strictly concave function on \((0,+\infty)\). For the estimate for \(M\), first we observe that the function \begin{align}
(a,+\infty) \ni x \mapsto \frac{\Gamma(x+a)\Gamma(x-a)}{\Gamma^2(x)} \label{eq:gamma-ratio-decreasing}
\end{align} is decreasing for all \(a>0\). Indeed, \begin{align*}
\frac{\dd }{\dd x } \log \bigg (\frac{\Gamma(x+a)\Gamma(x-a)}{\Gamma^2(x)} \bigg ) &=\psi(x+a)+\psi(x-a)-2\psi(x)<0
\end{align*} by strict concavity of \(\psi\) which implies~\eqref{eq:gamma-ratio-decreasing}. Next, using~\eqref{eq:gamma-ratio-decreasing} with \( x=1-a\) and \(x=1+a\), we obtain the inequality\begin{align*}
\frac{\Gamma(1+2a)\Gamma^2(1-a)}{\Gamma(1-2a)\Gamma^2(1+a)} <1 \qquad \text{for all } a \in (0,1/2).
\end{align*} The restriction \(a<1/2\) is required so that \(x>a\) when \(x=1-a\). In particular, we choose \(a=\frac{1-s}4\in (0,1/4)\), to obtain \begin{align*}
\frac{\Gamma\big(\frac{3-s}2\big)\Gamma^2\big(\frac{3+s}4\big)}{\Gamma\big(\frac{1+s}2\big)\Gamma^2\big(\frac{5-s}4\big)} <1 \qquad \text{for all } s \in (0,1).
\end{align*} The repeated applications of the identity \(\Gamma(x+1)=x\Gamma(x)\) give \begin{align*}
M = \bigg (\frac \pi {1+s}\bigg ) \bigg (\frac{1-s}{1+s}\bigg )\frac{\Gamma\big(\frac{3-s}2\big)\Gamma^2\big(\frac{3+s}4\big)}{\Gamma\big(\frac{1+s}2\big)\Gamma^2\big(\frac{5-s}4\big)} <\bigg (\frac \pi {1+s}\bigg ) \bigg (\frac{1-s}{1+s}\bigg )
\end{align*} by the previous inequality. Then \(\frac{1-s}{1+s} < \frac 2{2+s}\), so \begin{align*}
M< \frac {2\pi} {(1+s)(2+s)} 
\end{align*} as claimed.

For the estimate for \(\lambda\), we have \begin{align*}
\frac{\dd}{\dd s} \log \bigg (\frac{\Gamma \big (  \frac{3+s}2\big )^2 }{ \Gamma(1+s)} \bigg ) = \psi \bigg ( \frac{3+s}2\bigg ) - \psi(1+s). 
\end{align*} Since \(\psi\) is strictly increasing on \((0,+\infty)\) and \(\frac{3+s}2>1+s\) since \(s<1\),  it follows that the derivative above is postive. Hence, \begin{align*}
\frac{\Gamma \big (  \frac{3+s}2\big )^2 }{ \Gamma(1+s)} > \frac{\Gamma \big (  \frac{3}2\big )^2 }{ \Gamma(1)} = \frac{\pi }4
\end{align*} from which it follows that \begin{align*}
\lambda = 1- \frac{\Gamma \big (  \frac{3+s}2\big )^2 }{ \Gamma(1+s)} < 1- \frac \pi 4.
\end{align*}

Finally, from the defintions of \(A_{n,s}, B_{n,s}\) and the inequalities for \(M,\lambda\), we have\begin{align*}
A_{3,s}=\frac{M\Gamma(3+s)}{4\pi\Gamma(1+s)} = \frac{M(2+s)(1+s)}{4\pi} <\frac 12 <\frac \pi2 -1
\end{align*} and \begin{align*}
B_{3,s}=1-2\lambda >\frac \pi2 -1.
\end{align*}

For (b), by the duplication formula for the Gamma function and the identity \(\Gamma(x+1)=x\Gamma(x)\), we obtain \begin{align*}
A_{n,s} = \frac{\sqrt{\pi} \,\Gamma \big (\frac{1-s}2\big)\Gamma \big (\frac{n+1+s}2\big)\Gamma ^2\big (\frac{n+s}4\big) }{\Gamma \big (1 +\frac s2\big)\Gamma \big (\frac{3+s}2\big)\Gamma \big (\frac n2\big)\Gamma ^2\big (\frac{n-s-2}4\big)}.
\end{align*}Since \(\psi\) is strictly increasing, the function \(x\mapsto \frac{\Gamma(x+a)}{\Gamma(x)}\) is strictly on \((0,+\infty)\) for all \(a>0\). Consequently, \(A_{n,s}\) is increasing in \(n\), so \begin{align*}
A_{n,s}\geq A_{4,s}&= \frac{\sqrt{\pi} \,\Gamma \big (\frac{1-s}2\big)\Gamma \big (\frac{5+s}2\big)\Gamma ^2\big (1+\frac s4\big) }{\Gamma \big (1 +\frac s2\big)\Gamma \big (\frac{3+s}2\big)\Gamma ^2\big (\frac{2-s}4\big)}\\
&= \bigg (\frac{3+s}2\bigg)\frac{\sqrt{\pi}\, \Gamma \big (\frac{1-s}2\big)\Gamma ^2\big (1+\frac s4\big) }{\Gamma \big (1 +\frac s2\big)\Gamma ^2\big (\frac{2-s}4\big)}.
\end{align*}Next, using that the function in~\eqref{eq:gamma-ratio-decreasing} is decreasing with \(a= \frac s4\) and \(x=\frac12-\frac s4,1+\frac s4\), we obtain \begin{align*}
 \frac{\Gamma\big (1+\frac s2\big)}{\Gamma^2\big(1+\frac s4\big)} <  \frac{\sqrt{\pi}\,\Gamma \big(\frac {1-s}2\big )}{\Gamma^2\big(\frac {2-s}4\big)}.
\end{align*} Hence, \begin{align*}
A_{n,s}>\frac{3+s}2>1.
\end{align*} Furthermore, \(\lambda>0\) since \begin{align*}
\Gamma^2\bigg ( \frac{n+s}2\bigg )<\Gamma(n-1)\Gamma(1+s)
\end{align*}by strict log-convexity of the gamma function. Thus, we also have \begin{align*}
B_{n,s} =1-2\lambda<1. 
\end{align*}
\end{proof}
\printbibliography
\vfill
\end{document}